\documentclass[12pt,a4paper,oneside,onecolumn]{article}
\usepackage{mathrsfs}
\usepackage{amsfonts}
\usepackage{latexsym}
\usepackage{amsmath,amsthm}
\usepackage{amssymb}
\usepackage{epsf}
\usepackage{graphicx}
\usepackage{indentfirst}
\usepackage{cite}
\usepackage{color}
\usepackage{xcolor}
\usepackage{diagbox}
\usepackage{booktabs}
\usepackage{multirow}
\usepackage{tabularx}
\usepackage{rotating}
\usepackage{caption}

\theoremstyle{plain}
\newtheorem{thm}{\bf Theorem}[section]

\newtheorem{cor}[thm]{\bf Corollary}
\newtheorem{conj}[thm]{\bf Conjecture}

\newtheorem{lem}[thm]{\bf Lemma}

\newcommand{\OA}{\operatorname{OA}}
\newcommand{\NOA}{\operatorname{NOA}}
\newcommand{\FF}{\mathbb F}
\newcommand{\ZZ}{\mathbb Z}

\theoremstyle{definition}
\newtheorem{defi}{\bf Definition}
\newtheorem{exam}{\bf Example}

\theoremstyle{remark}
\newtheorem{rmk}{\bf Remark}

\title{\bf  New results on nested orthogonal arrays}
\author{Xiaodong Niu, Jianguo Lei, Zihong Tian$^{*}$\\
\small  {\it School of Mathematical Sciences, Hebei Normal University, Shijiazhuang, 050024, P.R.China}\\
}
\date{}
\begin{document}
\maketitle

\begin{center}
\center  {\bf Abstract}
\begin{minipage}{16cm}
{

\vspace{0.3cm} \ \ \ \
Nested orthogonal arrays play an important role in the design of
multi-fidelity computer experiments and nested space-filling designs.
In this paper, we develop several {\mbox methods} for constructing nested
orthogonal arrays by employing difference schemes, {\mbox resolvable}
orthogonal arrays, and direct products.
These methods yield infinite families of nested orthogonal arrays
with various strengths and level structures, thereby enriching
the existing construction theory of nested orthogonal arrays. \vspace{0.2cm}

 }
\end{minipage}
\end{center}

\vskip 0.5cm

 {  \begingroup\makeatletter  \let\@makefnmark\relax  \footnotetext{%
  \scriptsize\parbox{\linewidth}{%
    * Corresponding author: Zihong  Tian (tianzh68@163.com).\\
\textit{E-mail addresses:} nxd0721@163.com (X. Niu), leijg1964@hebtu.edu.cn (J. Lei)\\ }%
}\makeatother\endgroup}

\section{Introduction}
An \emph{orthogonal array} (OA), denoted by $\mathrm{OA}(N,s_1s_2\cdots s_k,t),$  is an $N\times k$ array with $N$ rows, $k$ columns, and strength $t$, whose $i$-th column takes values from a set of $s_i$ levels, and  each   $t$-tuple of levels occurs the same number of times as rows   in every $N \times t $ subarray. If $s_1 =s_2=\cdots= s_k = s,$ the OA is said to be \emph{symmetric}, denoted simply by OA$(N,k, s,t);$
otherwise, it is \emph{asymmetric}  or \emph{mixed}. If some columns have the same number of levels,
we use exponential notation to abbreviate the
parameters. For example,
$\OA(N,s_1^{k_1}s_2^{k_2}\cdots s_l^{k_l},t)$ denotes
an orthogonal array of strength $t$ with $N$ rows,
in which $k_i$ columns have $s_i$ levels for
$1\le i\le l$, $\sum_{i=1}^l k_i=k$.
Orthogonal arrays have found widespread application in various fields (see\cite{A.S,Mukerjee,Owen, McCarthy, lin10, G.D,Du}).
For a comprehensive account of the main results concerning orthogonal arrays, the reader is referred to the  monographs \cite{Dey,A.S,Yang1987}, as well as the handbook \cite{C.J}, and \cite{Pang,chen23,Chen.N,Cao}.

A \emph{nested orthogonal array} consists of an orthogonal array together with a subarray which is itself an orthogonal array, possibly with
fewer levels in some or all columns. More precisely, suppose that $A$ is an $\mathrm{OA}(N_1,s_1s_2\cdots s_k,t)$
and  $B$ is an $N_2\times k$ subarray of $A$. If $B$ is an
$\mathrm{OA}(N_2,r_1r_2\cdots r_k,t),\ r_i\le s_i,\ i\in\{1,2,\ldots,k\}$, with strict inequality for at least one $i$,
then $(A,B)$ is called a nested orthogonal array, denoted by $\mathrm{NOA}\bigl((N_1,N_2), (s_1s_2\cdots s_k,$ $r_1r_2\cdots r_k),t\bigr).$ If $s_1=s_2=\cdots=s_k=s$ and $r_1=r_2=\cdots=r_k=r$, it is denoted by $ \operatorname{NOA}((N_1,N_2),k,(s,r),t).$ Usually, $A$ is called outer array, $B$ is called inner array.
As in the case of OAs, we adopt the exponential notation
$\NOA((N_1,N_2),(s_1^{k_1}s_2^{k_2}\cdots s_l^{k_l},
r_1^{k_1}r_2^{k_2}\cdots r_l^{k_l}),t)$
to indicate that there are $k_i$ corresponding columns
with $s_i$ levels in the outer array and $r_i$ levels
in the inner array, for $1\leq i\leq l$.

Nested orthogonal arrays have important applications and significant practical value in many fields (see  \cite{Dey,17,16,14}). Early research mainly focused on symmetric  nested orthogonal arrays. Bounds for symmetric NOAs were established by Mukerjee et al. \cite{MQW}. Dey, Wang et al. \cite{Dey1,wang20131,wang2013} developed  some explicit constructions  for symmetric NOAs of strength 2 via finite fields, parallel flats, Latin squares and product methods. In recent years, considerable attention has shifted to  asymmetric nested orthogonal arrays \cite{Pang2024}. Lin et al. \cite{Lin} established lower bounds for asymmetric NOAs, and Pang et al. \cite{Pang2024,Pang2026} further investigated constructions of asymmetric NOAs and provided a detailed classification of saturated and flawless NOAs.  More recently, Niu et al. \cite{Niu} given a new lower bound of asymmetric NOAs.

These developments show that substantial progress has been made on asymmetric nested orthogonal arrays. Nevertheless, the general theory of NOAs is still far from complete. In particular, a noticeable gap remains between combinatorial lower bounds and explicit existence results, and many known constructions apply only to restricted parameter sets. For higher strengths, especially \(t\geq 3\), systematic constructions that cover broad classes of parameters are still limited. Thus, it is important to obtain further explicit families and to determine when a given construction is minimum-run optimal. Motivated by these problems, this paper investigates the constructions and existence of \(\mathrm{NOA}\bigl((N_1,N_2),(s_1s_2\cdots s_k,r_1r_2\cdots r_k),t\bigr)\)s.

The paper is organized as follows.
In Section~2, we recall the Rao bound for OAs and a lower bound for NOAs. Section~3 is devoted to the constructions of NOAs.
By employing difference schemes, resolvable orthogonal arrays, and direct products, we obtain several new infinite families
of NOAs, some of which attain the lower bound given in
\cite{Niu} and are therefore optimal.
Finally, Section~4 concludes the paper and discusses several
directions for further research.

\section{New results for nested orthogonal arrays}
In this section, we present some new infinite classes of nested orthogonal arrays by using the construction methods based on difference schemes, resolvable orthogonal arrays, and direct products.

Let $\mathbb{Z}_+$ denote  the set of positive integers. For   $k\in \mathbb{Z}_+$,   let $[k]=\{1,2,\ldots,k\}$, $I$ is a subset of $[k]$. In \cite{A.S}, Hedayat et al. established the well-known Rao bound for asymmetric  OAs.  Niu et al. \cite{Niu} given a new lower bound of asymmetric NOAs.

\begin{lem}[Rao bound for OAs \cite{A.S}]\label{Rao bound}
	If there is an	  OA$(N,s_1s_2\cdots s_k,t)$ with $s_1=\max\{s_j:j\in [k]\}$, then

	\[N \ge
	\begin{cases}
	\displaystyle \sum_{i=0}^{\frac{t}{2}}\sum_{|I|=i}\prod_{j\in I}(s_j-1), &  $t$ \ \text{is even}; \\[12pt]
	\displaystyle \sum_{i=0}^{\lfloor\frac{t}{2}\rfloor}\sum_{|I|=i}\prod_{j\in I}(s_j-1)
	\;+\;
	(s_1-1)\sum_{\substack{|I|=\lfloor\frac{t}{2}\rfloor \\ 1\not\in I}}
	\prod_{j\in I}(s_j-1), &   $t$  \ \text{is odd},
	\end{cases}\]
	where $\lfloor \frac{t}{2}\rfloor$ is the greatest integer less than or equal to $\frac{t}{2}$.
\end{lem}

\begin{lem}[\!\!\cite{Niu}]\label{lem:eigenvalues}
 Let  $s_i,r_i,k\in \mathbb{Z}_+, i\in [k]$, and $\frac{s_1}{r_1}=\max\{\frac{s_i}{r_i}: i\in [k]\}$. If there is an $\mathrm{NOA}\bigl((N_1,N_2), (s_1s_2\cdots s_k,$ $r_1r_2\cdots r_k),t\bigr),$ then
\small{ $$N_1 \ge \begin{cases}
\displaystyle N_2 \sum_{i=0}^{t/2} \sum_{\substack {I \subseteq [k]\\ |I|=i}} \prod_{j\in I} \left( \frac{s_j}{r_j} - 1 \right), & t \text{ even},\\[2.5em]
\displaystyle N_2 \left[ \sum_{i=0}^{\lfloor t/2 \rfloor} \sum_{\substack{I \subseteq \{1,\dots,k\}\\ |I|=i}} \prod_{j\in I} \left( \frac{s_j}{r_j} - 1 \right) + \left( \frac{s_1}{r_1} - 1 \right) \sum_{\substack{I \subseteq \{2,\dots,k\}\\ |I|=\lfloor t/2 \rfloor}} \prod_{j\in I} \left( \frac{s_j}{r_j} - 1 \right) \right], & t \text{ odd}.
\end{cases}$$}
\end{lem}

An $\mathrm{OA}(N, s_1 s_2 \cdots s_k, t)$ is called  \emph{tight} if it
attains the Rao bound, namely, the equality holds in Lemma~\ref{Rao bound}.
An $\operatorname{NOA}((N_1,N_2),
(s_1s_2\cdots s_k,r_1r_2\cdots r_k),t)$
is called \emph{optimal} if $N_1$ is the minimum possible
number of runs for fixed $N_2$, $s_i$, $r_i$ ($1\leq i\leq k$),
and $t$.
Equivalently, there does not exist an
$\operatorname{NOA}((N',N_2),
(s_1s_2\cdots s_k,r_1r_2\cdots r_k),t)$
with $N'<N_1$.
In particular, an NOA attaining the lower bound in
Lemma~\ref{lem:eigenvalues} is \emph{optimal}.

Below,
  gcd$(a_1,a_2,\dots,a_k)$ denotes  the greatest common divisor of $a_1,a_2,\dots,a_k$, and lcm$(a_1,$ $a_2,\dots,a_k)$ denotes the least common multiple of $a_1,a_2,\dots,a_k$.

\subsection{Constructions of NOAs via Difference schemes}

Let $G$ be an abelian group of order $s$. For $t \ge 1$, let $G^t$ denote the abelian group consisting of all $t$-tuples of elements in $G$ under usual vector addition, which has order $s^t$. Define$$G_0^t = \{(x_1,x_2, \dots, x_t) : x_1 = x_2=\dots = x_t \in G\},$$then $G_0^t$ is a subgroup of $G^t$ of order $s$. Its cosets are denoted by $G_i^t$, $i = 0,1, \dots, s^{t-1} - 1$. An $r \times c$ array $D$ based on $G$ is called a \emph{difference scheme of strength $t$}, if for every $r \times t$ subarray, when its rows are viewed as elements in $G^t$, each set $G_i^t$ ($i = 0, 1, \dots, s^{t-1} - 1$) appears an equal number of times.  It follows that $r$ is a multiple of $s^{t-1}$. We denote such an array by D$_t(r, c, s)$. Furthermore, for the case of $t=2$, the notation is abbreviated as D$(r,c,s)$.

\begin{lem}\label{lem:coset_characterization}
Let $G$ be an abelian group, and let $\mathbf{x}=(x_1,x_2,\ldots,x_t), \ \mathbf{y}=(y_1,y_2,\ldots,y_t)$
be two elements of $G^t$. Then $\mathbf{x}$ and $\mathbf{y}$ belong
to the same coset of $G_0^t$ if and only if
$
x_j-x_1=y_j-y_1,
\ j=2,3,\ldots,t.
$
\end{lem}

\begin{proof}
The elements $\mathbf{x}$ and $\mathbf{y}$ belong to the same coset
of $G_0^t$ if and only if
$
\mathbf{y}-\mathbf{x}\in G_0^t.
$
By the definition of $G_0^t$, this is equivalent to
$
y_1-x_1
=
y_2-x_2
=
\cdots
=
y_t-x_t.
$
Hence, for each $j=2,3,\ldots,t$,
$x_j-x_1=y_j-y_1.$
\end{proof}

 \begin{lem}\label{thm:general_DS_construction}
Let $G$ be a finite abelian group of order $s$, and let
$
\varphi_i:G^2\longrightarrow G,\ i\in[c],
$
be arbitrary mappings. Define a $s^2\times c$ array
\[
D=
\bigl(
\varphi_1(x,y),\varphi_2(x,y),\ldots,\varphi_c(x,y)
\bigr)_{(x,y)\in G^2}.\]
Then $D$ is a difference scheme of strength three if and only if,
for every three distinct indices $i,j,k\in [c]$, the mapping
$
T_{ijk}:G^2\longrightarrow G^2
$
defined by
$
T_{ijk}(x,y)
=
\bigl(
\varphi_j(x,y)-\varphi_i(x,y),
\varphi_k(x,y)-\varphi_i(x,y)
\bigr)
$
is a bijection.
\end{lem}

\begin{proof}
For any three distinct columns $i,j,k$, the corresponding
$s^2\times3$ subarray of $D$ consists of the rows
$
\bigl(
\varphi_i(x,y),
\varphi_j(x,y),
\varphi_k(x,y)
\bigr),
\ (x,y)\in G^2.
$
By Lemma~\ref{lem:coset_characterization}, two triples
$(a,b,c)$ and $(a',b',c')$ belong to the same coset of $G_0^3$
if and only if
$
b-a=b'-a'
\ \text{and}\
c-a=c'-a'.
$
Hence the coset containing
$
\bigl(
\varphi_i(x,y),
\varphi_j(x,y),
\varphi_k(x,y)
\bigr)
$
is uniquely determined by
$
\bigl(
\varphi_j(x,y)-\varphi_i(x,y),
\varphi_k(x,y)-\varphi_i(x,y)
\bigr)
=
T_{ijk}(x,y).
$
Since
$
|G^3/G_0^3|=s^2
$
and the array contains exactly $s^2$ rows, the three selected
columns form a difference scheme of strength $3$ if and only if
the $s^2$ rows represent all $s^2$ cosets of $G_0^3$ exactly once.
This is equivalent to requiring that
$
T_{ijk}:G^2\longrightarrow G^2
$
is bijective. Since this condition must hold for every choice of three columns,
the result follows.
\end{proof}

A Latin square of   order $n$ is an $n \times n$ array in which each cell contains a
single symbol from an $n$-set $S$, such that each symbol occurs exactly once in each
row and exactly once in each column.

\begin{lem}\label{Latin-square}
Let $L$ be a Latin square whose rows, columns  and symbols are labeled
by the elements of an abelian group $G$. The array
\[
 D(L)=\{(0,x,y,L(x,y)):x,y\in G\}
\]
is a difference scheme of strength three if and only if each map
$\tau_d(x)=L(x,x+d)-x$, $d\in G$, is a permutation of $G$.
\end{lem}
\begin{proof}
The triples containing the first column correspond to
\begin{center}
$(x,y)\mapsto(x,y)$, $(x,y)\mapsto(x,L(x,y))$, and
$(x,y)\mapsto(y,L(x,y))$,
\end{center}
 all bijections by the Latin property.
For the last three columns, Lemma~\ref{lem:coset_characterization} identifies the diagonal coset
by $(y-x,L(x,y)-x)$. Further, fixing $y-x=d$ gives $y=x+d$.
The last map is bijective precisely when every $\tau_d$ is a permutation.
\end{proof}

\begin{thm}\label{cor:four_five_column_DS}
Let $G$ be a finite abelian group of order $s$. Then the following
statements hold.

$(1)$ The $s^2\times4$ array
	$$
	D=
	\bigl(
	0,\ x,\ y,\ x+y
	\bigr)_{(x,y)\in G^2}
	$$
	is a difference scheme of strength $3$.\vspace{0.1cm}

$(2)$ If $\gcd(s,6)=1$, then the $s^2\times5$ array
	$$
	D=
	\bigl(
	0,\ x,\ y,\ x+y,\ 2x+3y
	\bigr)_{(x,y)\in G^2}
	$$
	is a difference scheme of strength $3$.
\end{thm}

\begin{proof}
For the first assertion, take
$$
\varphi_1(x,y)=0,\
\varphi_2(x,y)=x,\
\varphi_3(x,y)=y,\
\varphi_4(x,y)=x+y$$ in Lemma~\ref{thm:general_DS_construction}.
The four mappings corresponding to the choices of three columns are
\[
T_{123}(x,y)=(x,y),\
T_{124}(x,y)=(x,x+y),\
T_{134}(x,y)=(y,x+y),\
T_{234}(x,y)=(y-x,y).
\]
Their inverses are respectively
\[
T_{123}^{-1}(u,v)=(u,v),\
T_{124}^{-1}(u,v)=(u,v-u),\
T_{134}^{-1}(u,v)=(v-u,u),\
T_{234}^{-1}(u,v)=(v-u,v).
\]
It can be verified that all four mappings are bijections of $G^2$. Therefore, $D$ is a difference
scheme of strength $3$   from Lemma~\ref{thm:general_DS_construction}.

For the second assertion, define in addition $\varphi_5(x,y)=2x+3y.$
Since the first four columns have already been considered, it remains
only to verify the mappings corresponding to the triples containing
the fifth column. They are
$T_{125}(x,y)=(x,2x+3y),\ T_{135}(x,y)=(y,2x+3y),$ $
T_{145}(x,y)=(x+y,2x+3y),\
T_{235}(x,y)=(y-x,x+3y),$
$
T_{245}(x,y)=(y,x+3y),\
T_{345}(x,y)=(x,2x+2y).
$ Since $\gcd(s,6)=1$, the multiplication by $2$, $3$  and $4$ are
automorphisms of $G$. Therefore, the above mappings are all
bijections. Indeed, if their images are denoted by $(u,v)$, then
$(x,y)$ can be recovered uniquely as follows:
\[
\begin{array}{c|c}
\text{Mapping} & \text{Recovery of }(x,y)\\ \hline
T_{125} & x=u,\quad 3y=v-2u\\
T_{135} & y=u,\quad 2x=v-3u\\
T_{145} & x=3u-v,\quad y=v-2u\\
T_{235} & 4x=v-3u,\quad y=x+u\\
T_{245} & y=u,\quad x=v-3u\\
T_{345} & x=u,\quad 2y=v-2u
\end{array}
\]
Thus every $T_{ijk}$ associated with three distinct columns of $D$
is a bijection of $G^2$. By
Lemma~\ref{thm:general_DS_construction}, $D$ is also a difference
scheme of strength $3$.
\end{proof}

 The following result is an immediate consequence of
Theorem \ref{cor:four_five_column_DS}.

\begin{cor}\label{cor:nested_four_five_DS}
Let $r$ and $s$ be positive integers satisfying
$
r\mid s.
$
Then there exists a $\operatorname{D}_3(s^2,4,s) $ containing a $\operatorname{D}_3(r^2,4,r)$.
Moreover, if
$\gcd(s,6)=1,$ then there exists a $\operatorname{D}_3(s^2,5,s)$ containing a $\operatorname{D}_3(r^2,5,r)$.
 \end{cor}

\begin{proof}
Let $G=\mathbb{Z}_s$,  the additive group of integers modulo $s$, and
$H=\left\{
0,\frac{s}{r},2\frac{s}{r},\ldots,
(r-1)\frac{s}{r}
\right\}.
$
Then $H$ is a subgroup of $G$ of order $r$, and
$
H\cong\mathbb{Z}_r.
$
By Theorem~\ref{cor:four_five_column_DS},
$ D(G)=\bigl(0,x,y,x+y\bigr)_{(x,y)\in G^2}$
is a   $\operatorname{D}_3(s^2,4,s).$
Restricting $x$ and $y$ to $H$ gives the subarray
$D(H)=\bigl(0,x,y,x+y\bigr)_{(x,y)\in H^2},$
which is  a $\operatorname{D}_3(r^2,4,r)$.

If, in addition,
$
\gcd(s,6)=1,
$
then $r\mid s$ implies
$
\gcd(r,6)=1.
$
Again by Theorem~\ref{cor:four_five_column_DS},
$
D(G)
=
\bigl(
0,x,y,x+y,2x+3y
\bigr)_{(x,y)\in G^2}
$
is a $\operatorname{D}_3(s^2,5,s).$
Since $H$ is a subgroup of $G$, for $x,y\in H$ we have
$
x+y\in H
\ \text{and}\
2x+3y\in H.
$
Hence the rows indexed by $(x,y)\in H^2$ form the subarray
$
D(H)
=
\bigl(
0,x,y,x+y,2x+3y
\bigr)_{(x,y)\in H^2},
$
which is   a $\operatorname{D}_3(r^2,5,r).$
\end{proof}

The preceding result gives nested difference schemes under the
divisibility condition $r\mid s$. We next show that this condition
is not necessary for four-column difference schemes.

\begin{thm}\label{thm:product_nested_DS}
Let $G$ and $H$ be finite abelian groups of orders $s$ and $r$,
respectively. Suppose that
$
L_s=(\ell^{(s)}_{x,y})_{x,y\in G}
$
and
$
L_r=(\ell^{(r)}_{u,v})_{u,v\in H}
$
are Latin squares such that the corresponding arrays
$
D(L_s)
=
\bigl(
0,x,y,\ell^{(s)}_{x,y}
\bigr)_{x,y\in G}
$
and
$
D(L_r)
=
\bigl(
0,u,v,\ell^{(r)}_{u,v}
\bigr)_{u,v\in H}
$
are difference schemes of strength $3$.
If $L_r$ is a sub-Latin square of $L_s$, then
there exists a $\operatorname{D}_3((sm)^2,4,sm)$, which contains a
$\operatorname{D}_3((rm)^2,4,rm)$ as  its subarray  for any positive integer $m$.
\end{thm}

\begin{proof}
Let $K$ be an abelian group of order $m$. Define
$
\widetilde{G}=G\times K
$
and define a Latin square of order $sm$ by
$
\widetilde{L}_s
\bigl((x,a),(y,b)\bigr)
=
\bigl(
\ell^{(s)}_{x,y},a+b
\bigr).
$
Since $L_s$ is a Latin square and the addition table of $K$ is a
Latin square, $\widetilde{L}_s$ is also a Latin square.

For
$
(d,e)\in G\times K,
$
we have
$
\begin{aligned}
&\widetilde{L}_s
\bigl((x,a),(x+d,a+e)\bigr)
-(x,a)
=
\bigl(
\ell^{(s)}_{x,x+d}-x,
a+e
\bigr).
\end{aligned}
$
Since
$
x\mapsto
\ell^{(s)}_{x,x+d}-x
$
is a permutation of $G$ and
$
a\mapsto a+e
$
is a permutation of $K$, then the above mapping is a permutation of
$G\times K$. Hence $\widetilde{L}_s$ yields a
$
\operatorname{D}_3((sm)^2,4,sm).
$

Similarly, using
$
\widetilde{H}=H\times K
$
and
$
\widetilde{L}_r
\bigl((u,a),(v,b)\bigr)
=
\bigl(
\ell^{(r)}_{u,v},a+b
\bigr),
$
we obtain a
$
\operatorname{D}_3((rm)^2,4,rm).
$
Since $L_r$ is a sub-Latin square of $L_s$, the resulting smaller
difference scheme is a subarray of the larger one.
\end{proof}

\begin{exam}\label{ex:2in5}
Consider the Latin square
\small{\[
L_5=
\left(
\begin{array}{cc|ccc}
0&1&2&3&4\\
1&0&3&4&2\\ \hline
2&4&0&1&3\\
3&2&4&0&1\\
4&3&1&2&0
\end{array}
\right).
\]}
Its upper-left \(2\times2\) subarray is
$
L_2=
\begin{pmatrix}
0&1\\
1&0
\end{pmatrix},
$
which is the addition table of \(\mathbb Z_2\). For \(d\in\mathbb Z_5\), define
$
\tau_d(x)=L_5(x,x+d)-x.
$
The corresponding values are
\small{\[
\begin{array}{c|ccccc}
d
&\tau_d(0)
&\tau_d(1)
&\tau_d(2)
&\tau_d(3)
&\tau_d(4)
\\ \hline
0&0&4&3&2&1\\
1&1&2&4&3&0\\
2&2&3&1&0&4\\
3&3&1&0&4&2\\
4&4&0&2&1&3
\end{array}
\]}
Obviously, each row is a permutation of \(\mathbb Z_5\). Hence, \(L_5\) yields a
$
\operatorname{D}_3(25,4,5)
$ by Lemma~\ref{Latin-square}.
Moreover, \(L_2\) is the addition table of \(\mathbb Z_2\), which
also satisfies the condition of Lemma~\ref{Latin-square}.
Therefore, it yields a
$
\operatorname{D}_3(4,4,2).
$
As  \(L_2\) is the upper-left subarray of \(L_5\),
the $\operatorname{D}_3(4,4,2)$ is a subarray of the
$\operatorname{D}_3(25,4,5).$

Similarly, consider
\small{\[
L_7=
\left(
\begin{array}{cc|ccccc}
0&1&2&4&3&5&6\\
1&0&6&5&4&3&2\\ \hline
2&3&5&6&0&4&1\\
4&2&0&1&5&6&3\\
3&4&1&2&6&0&5\\
5&6&3&0&1&2&4\\
6&5&4&3&2&1&0
\end{array}
\right),
\]}
whose upper-left \(2\times2\) subarray is again \(L_2\). For
\(d\in\mathbb Z_7\), define
$
\tau_d(x)=L_7(x,x+d)-x.
$
The corresponding values are
\small{\[
\begin{array}{c|ccccccc}
d
&\tau_d(0)
&\tau_d(1)
&\tau_d(2)
&\tau_d(3)
&\tau_d(4)
&\tau_d(5)
&\tau_d(6)
\\ \hline
0&0&6&3&5&2&4&1\\
1&1&5&4&2&3&6&0\\
2&2&4&5&3&1&0&6\\
3&4&3&2&0&6&1&5\\
4&3&2&6&1&0&5&4\\
5&5&1&0&6&4&2&3\\
6&6&0&1&4&5&3&2
\end{array}
\]}
Again, each row is a permutation of \(\mathbb Z_7\). Hence, \(L_7\) yields a
$
\operatorname{D}_3(49,4,7)
$ by
Lemma~\ref{Latin-square}.
Since its upper-left \(2\times2\) subarray is \(L_2\),   the
$\operatorname{D}_3(4,4,2)$ is a subarray of the
$\operatorname{D}_3(49,4,7).$
\end{exam}

\begin{exam}\label{ex:3in7}
Consider the Latin square
\small{\[L_7=
\left(
\begin{array}{ccc|cccc}
0&1&2&3&4&5&6\\
1&2&0&4&5&6&3\\
2&0&1&6&3&4&5\\ \hline
3&4&5&0&6&1&2\\
5&6&3&1&0&2&4\\
4&5&6&2&1&3&0\\
6&3&4&5&2&0&1
\end{array}
\right).
\]}
Its upper-left $3\times3$ subarray is
$
L_3=
\begin{pmatrix}
0&1&2\\
1&2&0\\
2&0&1
\end{pmatrix},
$
which is the addition table of $\mathbb{Z}_3$. For $d\in\mathbb{Z}_7$, define
$
\tau_d(x)=L_7(x,x+d)-x.
$
The corresponding values are
\small{\[
\begin{array}{c|ccccccc}
d
&\tau_d(0)
&\tau_d(1)
&\tau_d(2)
&\tau_d(3)
&\tau_d(4)
&\tau_d(5)
&\tau_d(6)
\\ \hline
0&0&1&6&4&3&5&2\\
1&1&6&4&3&5&2&0\\
2&2&3&1&5&0&6&4\\
3&3&4&2&6&1&0&5\\
4&4&5&3&0&2&1&6\\
5&5&2&0&1&6&4&3\\
6&6&0&5&2&4&3&1
\end{array}
\]}

\noindent Each row is a permutation of $\mathbb{Z}_7$. Hence,
 $L_7$ yields a
$
\operatorname{D}_3(49,4,7)
$ by Theorem~\ref{cor:four_five_column_DS}.
Since $L_3$ is the addition table of $\mathbb{Z}_3$, it yields a
$
\operatorname{D}_3(9,4,3).
$
Therefore, the
$\operatorname{D}_3(9,4,3)$ is a subarray of the
$\operatorname{D}_3(49,4,7).$

For the order-5 and order-7 Latin squares in Example \ref{ex:2in5}, the
difference schemes contain the seven rows
\[
\begin{gathered}
 (0,0,0,0),\ (0,0,1,1),\ (0,1,0,1),\ (0,1,1,0),\\
 (0,0,-1,-1),\ (0,-1,0,-1),\ (0,-1,-1,0).
\end{gathered}
\]
Their developments contain   eight binary $4$-tuples of even weight, and thus form an $\OA(8,4,2,3)$.
\end{exam}

The above examples suggest a possible general pattern. In particular,
for $r=2$ and $r=3$, there exists a $\operatorname{D}_3((2r+1)^2,4,2r+1),$ which contains a subarray
$\operatorname{D}_3(r^2,4,r)$.
This motivates the following conjecture.

\begin{conj}\label{conj:2r1}
For every integer $r\ge2$, there exists a $\operatorname{D}_3((2r+1)^2,4,2r+1),$ which contains a subarray
$\operatorname{D}_3(r^2,4,r)$.
\end{conj}
Combining Examples~\ref{ex:2in5} and \ref{ex:3in7} with
Theorem~\ref{thm:product_nested_DS}, we obtain the following infinite
family.

\begin{cor}\label{cor:2q5q}
For every positive integer $m$, there exists a $D_3(25m^2,4,5m)$  containing a subarray $D_3(4m^2,4,2m)$, a
$D_3(49m^2,4,7m)$ containing a subarray $D_3(4m^2,4,2m)$, a $D_3(49m^2,4,7m)$  containing a subarray $D_3(9m^2,4,3m)$.
\end{cor}

\begin{lem}[\!\!\cite{A.S1}]\label{DM} Let $D$ be a $D_t(r, c, s)$ based on a finite abelian group $(G, +)$, and let $g_1,g_2, \dots, g_{s-1}$ denote all non-zero elements of $G$. For each $g \in G$, let $D+g$ denote the difference scheme obtained by adding $g$ to every element of $D$. Then the array $$ \begin{pmatrix} D \\ D + g_1 \\ \vdots \\ D + g_{s-1} \end{pmatrix}$$
is an OA$(rs, c, s, t)$.
\end{lem}

\begin{thm}\label{cor:nested_DS_to_NOA}
Let $G$ be a   abelian group of order $s$, and let $H$ be a
subgroup of $G$ of order $r$, $r<s$. Suppose that a
$\operatorname{D}_3(s^2,c,s)$ over $G$ contains a
$\operatorname{D}_3(r^2,c,r)$ over $H$ as a subarray.
Then there exists an
$
\operatorname{NOA}\bigl((s^3,r^3),c,(s,r),3\bigr).
$
\end{thm}

\begin{proof}
By Lemma~\ref{DM}, developing the
$\operatorname{D}_3(s^2,c,s)$ over $G$ gives an
$
\operatorname{OA}(s^3,c,s,3).
$
Similarly, developing the
$\operatorname{D}_3(r^2,c,r)$ over $H$ gives an
$
\operatorname{OA}(r^3,c,r,3).
$
Since $H\leq G$ and the smaller difference scheme is a subarray of
the larger one, the development over $H$ is contained in the
development over $G$. Hence the latter orthogonal array contains the
former as a subarray, i.e.,
$
\operatorname{NOA}\bigl((s^3,r^3),c,(s,r),3\bigr)
$
exists.
\end{proof}

\begin{cor}\label{cor:new_NOAs}
Let $r$ and $s$ be positive integers, $1\leq r <s$  and $r\mid s$.
Then there exists an
$
\operatorname{NOA}\bigl((s^3,r^3),4,(s,r),3\bigr).
$
Moreover, if
$
\gcd(s,6)=1,
$
then there also exists an
$
\operatorname{NOA}\bigl((s^3,r^3),5,(s,$ $r),3\bigr).
$
\end{cor}

\begin{proof}
By Corollary \ref{cor:nested_four_five_DS} and Theorem \ref{cor:nested_DS_to_NOA},  the conclusion holds.
\end{proof}

\begin{thm}\label{cor:optimal_four_column_NOA}
For every positive integer $r$, there exists an optimal
$
\mathrm{NOA}\bigl((8r^3,r^3),4,(2r,r),3\bigr).
$
\end{thm}

\begin{proof}
Taking $s=2r$ in Corollary~\ref{cor:new_NOAs} gives an
$
\mathrm{NOA}\bigl((8r^3,r^3),4,(2r,r),3\bigr).
$
On the other hand, by Lemma~\ref{lem:eigenvalues}, with
$
d_j=\frac{2r}{r}=2, \
 j\in\{1,2,3,4\},
$
we have
$
N
\ge
r^3\left(1+4+3\right)
=
8r^3.
$
Thus the constructed nested orthogonal array attains the lower
bound and is therefore optimal.
\end{proof}

\begin{thm}\label{s^3p^3}
Let $s\ge3$ and $p=2^h$, where $h\ge1$. Then there exists an
$
 \NOA((s^3p^3,4p^3),$ $(s^4p^{p+1},  2^4p^{p+1}),3).
$	
\end{thm}
\begin{proof}
Define
\[
\begin{aligned}
 A_0&=\{z=(z_1,z_2,z_3,z_4)\in\ZZ_s^4:z_1+z_4=z_2+z_3\};\\
 A_1&=\{z=(z_1,z_2,z_3,z_4)\in\ZZ_s^4:z_1+z_2=z_3+z_4\}.
\end{aligned}
\]
over $\ZZ_s$.  As any three coordinates of $z$ uniquely determine the fourth, so each
$A_i$ is an $\OA(s^3,4,s,3)$, $i=0,1$. Further, it is easy to find that
\[
\begin{aligned}
 B_0&=\{(0000),(1111),(0011),(1100)\}\subseteq A_0,\\
 B_1&=\{(0101),(1010),(0110),(1001)\}\subseteq A_1.
\end{aligned}
\]
Then $B_0\cup B_1$ forms an  $\OA(8,4,2,3)$.

Let $\FF_p$ be the finite field of order $p$. For $a,b,c\in\FF_p$, define
\[
f_t(a,b,c)=a+bt+ct^2,\quad t\in\FF_p,\qquad f_\infty(a,b,c)=c.
\]
Each triple $(a,b,c)$ yields a row vector whose entries are the values of $f_t$ for all $t\in\FF_p$ together with $f_\infty$, giving $p+1$ coordinates in total.
Let $C$ denote the array formed by collecting all $p^3$ such row vectors.
By the Vandermonde determinant, any three coordinate functions $f_{t_1},f_{t_2},f_{t_3}$ with distinct $t_1,t_2,t_3\in\FF_p$ are linearly independent.
Moreover, any two distinct $f_{t_1},f_{t_2}$ ($t_1,t_2\in\FF_p$) together with $f_\infty$ are also linearly independent.
Consequently, $C$ is an $\OA(p^3,p+1,p,3)$.

Take a nonzero $\mathbb{F}_2$-linear mapping $\ell\colon\mathbb{F}_p\to\mathbb{F}_2$, and define $C_i$ to be the subarray of $C$ consisting of all rows satisfying $\ell(b)=i$, $i=0,1$.
Each $C_i$ contains $p^3/2$ rows and has strength two. For a fixed $b$, the mapping sending $(a,c)$ to any prescribed pair of coordinate functions is bijective.
Given distinct finite parameters $t\neq v$, the corresponding determinant satisfies
\[
v^2-t^2=(v-t)^2\neq 0
\]
in characteristic two. For one finite coordinate function together with $f_\infty$, the associated determinant equals $1$.
It follows that every level pair appears exactly $p/2$ times in each $C_i$.

We now construct the following disjoint unions by concatenating the coordinate blocks:
\[
\begin{aligned}
T &= (A_0\times C_0)\mathbin{\dot\cup}(A_1\times C_1),\\
T_0 &= (B_0\times C_0)\mathbin{\dot\cup}(B_1\times C_1).
\end{aligned}
\]
The numbers of runs of $T$ and $T_0$ are $s^3p^3$ and $4p^3$, respectively, and $T_0\subseteq T$.
We classify any three-column projection according to the integer $j$, which counts how many columns are chosen from the first four columns.
The frequency of each prescribed level tuple is tabulated below:
\[
\begin{array}{c|cccc}
j & 3 & 2 & 1 & 0\\
\hline
T & p^3 & sp^2 & s^2p & s^3\\
T_0 & p^3/2 & p^2 & 2p & 4
\end{array}
\]
For $T$, the cases $j=3,2,1$ follow from the strength property of the $A_i$ together with the common zero-, one-, and two-dimensional projection counts of the $C_i$, $i=0,1$.
The case $j=0$ relies on $|A_0|=|A_1|=s^3$ and the identity $C_0\mathbin{\dot\cup} C_1=C$.
For $T_0$, the cases $j=3,2,1$ follow from the strength-three property of $B_0\mathbin{\dot\cup} B_1$ combined with the same projection counts for the $C_i$, $i=0,1$.
We remark that the individual subarrays $B_i$ are not required to have strength two.
The case $j=0$ follows from $|B_0|=|B_1|=4$.
Each listed frequency equals the total number of runs divided by the product of the levels of the selected columns.
Consequently, both $T$ and $T_0$ are arrays of strength three, and the condition $s>2$ ensures that the nesting is strict.
\end{proof}

\begin{rmk}
For \(s=3\), the existence of an
$
\NOA\bigl((27p^3,4p^3),(3^4p^{p+1},2^4p^{p+1}),3\bigr)
$
is already known \cite{Lin1}.
\end{rmk}


%
%

\begin{exam}\label{cor:NOA_5_7_2}
There exists an optimal
$
\mathrm{NOA}\bigl((125,8),4,(5,2),3\bigr)
$
and an optimal
$
\mathrm{NOA}\bigl((343,8),4,$ $(7,2),3\bigr).
$
\end{exam}

\begin{proof}
By Example~\ref{ex:2in5}, there exist a $\mathrm{D}_3(25,4,5)$ and a $\mathrm{D}_3(49,4,7)$.
By Lemma~\ref{DM}, their developments are respectively an $\mathrm{OA}(125,4,5,3)$ and an $\mathrm{OA}(343,4,7,3)$,  each containing an $\mathrm{OA}(8,4,2,3)$.
Hence the asserted NOAs exist.

Furthermore, any $\mathrm{OA}(N,4,s,3)$ satisfies
$N=\lambda s^3$
for some positive integer $\lambda$. Here, the both NOAs satisfy $N=s^3$.
Therefore,   they are optimal.
\end{proof}

  For $ s\geq 4$ and $2\mid s$, there exists an
$ \operatorname{NOA}\bigl((s^3,8),4, (s,2),3\bigr) $ by  Corollary \ref{cor:new_NOAs}.
  Example~\ref{cor:NOA_5_7_2} shows that
the same optimality can also be achieved for the nondivisible cases
$s=5$ and $s=7$. This suggests that such optimal NOAs may exist for every odd integer $s\ge5$, which motivates the following conjecture.

\begin{conj}\label{conj:s_2}
For every odd integer $s\ge5$, there exists a
$\mathrm{D}_3(s^2,4,s)$ whose development contains an
$\mathrm{OA}(8,4,2,3)$. Consequently, there exists an optimal
$
\mathrm{NOA}\bigl((s^3,8),4,(s,2),3\bigr).
$
\end{conj}

\begin{thm}\label{thm:nested_kronecker}
For each $j\in[k]$, let $G_j$ be an abelian group of order $s_j$ and
$H_j\le G_j$ a subgroup of order $r_j$. Suppose that there exists an
$\OA(N_1,s_1s_2\cdots s_k,3)$ containing an $\OA(N_2,r_1r_2\cdots r_k,3)$,
where the $j$-th nested symbol set is identified with $H_j$,
and there is at least one strict level reduction.
Assume further that for every $j$,  \(D_j\) is a
\(D_3(r,c_j,s_j)\) over \(G_j\)  with \(c_j\ge3\),
containing a \(D_3(r_0,c_j,r_j)\) over \(H_j\), denoted by \(D_j^0\).
Then there exists an
$ \NOA\bigl((N_1r,N_2 r_0),
(s_1^{c_1}\cdots s_k^{c_k},r_1^{c_1}\cdots$ $r_k^{c_k}),3\bigr).$
\end{thm}

\begin{proof}
Denote the base array by $A=(A_{a,j})$.
Independently permute the rows of each $D_j$ so that
$D_j(e,l)=D_j^0(e,l)$ for all $1\le e\le r_0$ and $l\in[c_j]$.
Such an ordering is feasible owing to the containment with multiplicities.
Define
\[
T_{(a,d),(j,l)}=A_{a,j}+D_j(d,l),
\qquad a\in[N_1],\ d\in[r],\ l\in[c_j],
\]
where addition is performed in $G_j$. This array has $N_1r$ rows.
A strength-three difference scheme possesses uniform pair differences:
each value of $D_j(d,l_2)-D_j(d,l_1)$ occurs $r/s_j$ times.
This property follows by selecting a third column and marginalizing
the uniform pair differences that characterize a diagonal coset.

When three output columns come from distinct base factors,
for each fixed $d$ the base array yields $N_1/(s_i s_j s_h$) occurrences
of each prescribed tuple, which gives a total count $N_1 r/(s_i s_j s_h)$.
When two columns arise from factor $i$ and one from a different factor $j$,
the required configuration imposes one difference condition on $D_i$;
precisely $r/s_i$ indices $d$ satisfy this condition.
For each such $d$, there are $N_1/(s_i s_j)$ compatible base rows,
leading to a total frequency $N_1 r/(s_i^2 s_j)$.
When all three columns belong to factor $i$, the target tuple specifies
a diagonal coset of $G_i^3$. This coset appears on $r/s_i^2$ rows of the difference scheme,
and each such row pairs with a base level that occurs $N_1/s_i$ times.
The resulting frequency is $N_1r/s_i^3$.
Hence $T$ has strength three.

We carry out the same construction using the inner base array and the $D_j^0$,
with addition taken in $H_j$, to produce an array of $N_2 r_0$ rows of strength three.
Its indices correspond to the selected inner base runs together with $1\le d\le r_0$.
At these indices the entries of the difference schemes coincide,
and the group operations on the subgroup are consistent with those in the ambient group.
It follows that every run of this inner array is contained in $T$, which establishes the nesting property.
\end{proof}

\begin{rmk}
The outer-array construction given in Theorem \ref{thm:nested_kronecker}
is closely related to Construction 3.11 in \cite{ChenLei}.
The present result extends that construction to the nested setting by
simultaneously applying compatible difference schemes to the outer and
inner arrays and preserving the containment relation between them.
Thus, Theorem \ref{thm:nested_kronecker} may be viewed as a nested
version of the construction in \cite{ChenLei}.
\end{rmk}

\begin{exam}\label{ex:256}
There exists an optimal
$
\operatorname{NOA}\bigl((256,32),(4^4 2^{12},2^{16}),3\bigr).
$

By \cite{Niu}, there exists an
$
\operatorname{NOA}\bigl((16,8),(4^1 2^3,2^4),3\bigr).
$ Let \(A'\subseteq A\), where
\(A\) is an \(\operatorname{OA}(16,4^1 2^3,3)\) and
\(A'\) is an \(\operatorname{OA}(8,4,2,3)\).
By relabeling the levels in the first column if need, we may
assume that the two levels appearing in the first column of \(A'\)
are \(0\) and \(2\). Thus,
$
H=\{0,2\}
$
is a subgroup of \(\mathbb Z_4\) isomorphic to \(\mathbb Z_2\).
Consider the difference scheme over \(\mathbb Z_4\)
\[
D_1=\{(0,x,y,x+y):x,y\in\mathbb Z_4\}.
\]
Then \(D_1\) is a \(\operatorname{D}_3(16,4,4)\). Restricting
\(x,y\) to \(H\) gives
\[
D_0=
\begin{pmatrix}
0&0&0&0\\
0&0&2&2\\
0&2&0&2\\
0&2&2&0
\end{pmatrix},
\]
which is a \(\operatorname{D}_3(4,4,2)\) under the natural identification \(H\cong\mathbb Z_2\).

Let \(\widetilde D_0\) denote the corresponding
\(\operatorname{D}_3(4,4,2)\) over \(\mathbb Z_2\), and let
\(D_2\) be obtained by repeating \(\widetilde D_0\) four times.
Then \(D_2\) is a \(\operatorname{D}_3(16,4,2)\) satisfying
\(\widetilde D_0\subseteq D_2\).

Write \(A=(A_1,A_2)\), where \(A_1\) is the \(4\)-level column
and \(A_2\) comprises the three \(2\)-level columns.
By Theorem~\ref{thm:nested_kronecker}, using \(D_1\) for the
\(4\)-level column and \(D_2\) for the three \(2\)-level columns,
we obtain an
$
\operatorname{NOA}\bigl(
(256,32),(4^4 2^{12},2^{16}),3
\bigr).
$
It remains to verify that this NOA attains the lower bound in
Lemma~\ref{lem:eigenvalues}. For an
$
\operatorname{NOA}\bigl(
(N,32),(4^4 2^{12},2^{16}),3
\bigr),
$
let
$
x_i=\frac{s_i}{r_i}-1.
$
Then
$
x_1=x_2=x_3=x_4=1,
\
x_5=\cdots=x_{16}=0.
$
Hence, by Lemma~\ref{lem:eigenvalues},
\[
\begin{aligned}
N
&\ge
32\left(
1+\sum_{i=1}^{16}x_i
+x_1\sum_{j=2}^{16}x_j
\right)=
32(1+4+3)
=256.
\end{aligned}
\]
Since the construction above has exactly \(256\) runs, it meets
the lower bound. Therefore, the
$
\operatorname{NOA}\bigl(
(256,32),(4^4 2^{12},2^{16}),3
\bigr)
$
is optimal.
\end{exam}

\begin{exam}\label{ex:864}
There exists an optimal $\NOA((864,32),(6^4 2^{12},2^{16}),3)$.
\end{exam}
\begin{proof}
For $z\in\mathbb Z_6$ and $a,b\in\mathbb{F}_2$, define the row
\[
(z,a,b,a+b+\epsilon_z),
\]
where $(\epsilon_0,\epsilon_1,\dots,\epsilon_5)=(0,0,0,1,1,1)$.
These rows form an $\OA(24,6^1 2^3,3)$.
Every triple consisting of one entry from the first column and two entries from the binary columns appears exactly once.
Each tuple on the last  three columns occurs three times, because each parity class is assigned to three values of $z$.
Restricting to $z=0,3$ and relabeling these two values as $0$ and $1$ yields an $\OA(8,4,2,3)$, which provides the seed NOA.

Take $D_1=\{(0,x,y,x+y):x,y\in\mathbb Z_6\}$, which has 36 rows, for the $6$-level factor.
Restricting $x,y$ to $\{0,3\}$ yields a nested $\mathrm{D}_3(4,4,2)$.
For each binary base factor, we employ nine copies of $\mathrm{D}_3(4,4,2)$, keeping one copy as the inner sub-scheme. Theorem \ref{thm:nested_kronecker} yields $24\cdot 36=864$ outer rows and $8\cdot 4=32$ inner rows with the claimed column levels.
Lemma~\ref{lem:eigenvalues} gives the lower bound $N\ge 32(1+8+12)=672$.
Moreover, three among the four $6$-level columns impose the divisibility condition $216\mid N$.
Hence $N\ge 216\lceil 672/216\rceil=864$, and this construction achieves the bound.
\end{proof}

\begin{thm}\label{thm:optimal-extension}
Suppose an $\NOA((N_1,N_2),(s_1s_2\cdots s_k,r_1r_2\cdots r_k),3)$ exists
such that $s_j/r_j\in\{1,2\}$ for  $j \in [k]$. Let
$c=|\{j:s_j=2r_j\}|\ge1,
v=\operatorname{lcm}(r_1^2,r_2^2,\ldots,r_k^2).$
Assume further that $N_1=2cN_2$.
Then there exists an optimal
$
\NOA\bigl((4vN_1,vN_2),(s_1^4s_2^4\cdots s_k^4,r_1^4r_2^4\cdots r_k^4),3\bigr).
$
\end{thm}

\begin{proof}
Relabel the nested symbol sets so that each inner symbol set is a subgroup $H_j$ of $ G_j=\mathbb Z_{s_j}$ with $|H_j|=r_j$, $j\in [k]$.
Define
\[
D_j=\{(0,x,y,x+y):x,y\in G_j\},\quad
E_j=\{(0,x,y,x+y):x,y\in H_j\}.
\]
These are difference schemes  $\mathrm{D}_3(s_j^2,4,s_j)$ and $\mathrm{D}_3(r_j^2,4,r_j)$, and  $E_j$ is a subarray of $D_j$. Set $a_j=v/r_j^2$.
When $s_j=2r_j$, repeat each scheme $a_j$ times to obtain schemes with $4v$ and $v$ rows, respectively.
When $s_j=r_j$, repeat $D_j$ a total of $4a_j$ times to form the outer scheme,
and take $a_j$ disjoint copies of $E_j$ as the inner sub-scheme.
In both cases the resulting schemes have $4v$ outer rows and $v$ inner rows.
Theorem~\ref{thm:nested_kronecker} then produces the claimed nested array.

Precisely $4c$ output factors have nesting ratio $2$.
By Lemma~\ref{lem:eigenvalues},
\[
N_1\ge vN_2\bigl\{1+4c+(4c-1)\bigr\}=8cvN_2.
\]
The outer run size of the construction is $4vN_1=4v(2cN_2)=8cvN_2$.
Hence, it meets the lower bound, and the resulting NOA is optimal.
\end{proof}
\begin{rmk}
The construction preserves the attainment of the lower bound from Lemma~\ref{lem:eigenvalues}.
By induction, after $j>0$ iterations we obtain an optimal
\[
\NOA\left(((4v)^jN_1,v^jN_2),
(s_1^{4^j}s_2^{4^j}\cdots s_k^{4^j},r_1^{4^j}r_2^{4^j}\cdots r_k^{4^j}),3\right).
\]
The number of factors with nesting ratio $2$ becomes $4^j c$.
Moreover, repeated application of this procedure does not change the value of $v$,
since $v$ is determined by the inner level sizes $r_j$.
Therefore, every seed NOA satisfying the equality condition $N_1=2cN_2$
generates an infinite family of optimal NOAs that attain the lower bound.
 \end{rmk}

\subsection{Constructions of NOA via resolvable orthogonal arrays}
\begin{defi}[\!\!\cite{A.S}]
An  OA$(N, k, s, 2)$ is said to be \emph{$a$-resolvable} if it is statistically equivalent to the juxtaposition of $N/as$ arrays such that each factor occurs in each of these arrays $a$ times at each level. A $1$-resolvable orthogonal array is also called \emph{completely resolvable}.
\end{defi}

For two vectors $\mathbf{x}=(x_1, x_2,\dots, x_k)$ and $\mathbf{y}=(y_1, y_2,\dots, y_k)$, we say that they are  \emph{disjoint}  if $x_i \neq y_i$ for all $1 \le i \le k$.

\begin{lem}\label{lem:disjoint-rows}
Let \(k\geq2\) and \(r\geq2\). Suppose that there exists an
  \(\mathrm{OA}(N,k,s,2)\). If
$s^2-k(r-1)s+(k-1)(r-1)>0,$
then the OA  contains at least \(r\) pairwise disjoint rows.
\end{lem}
\begin{proof}
Let $A$ be an \(\mathrm{OA}(N,k,s,2)\). Suppose that
  \(m\) pairwise disjoint rows  \(\mathbf{x}_1,\mathbf{x}_2,\ldots,\mathbf{x}_m\) are selected from $A$, \(1\leq m<r\). Fix \(\mathbf{x}_i\), and for each \(j\in[k]\), let
\(E_{i,j}\) be the set of rows of \(A\) that agree with
\(\mathbf{x}_i\) in the \(j\)-th column. Since \(A\) is an $\mathrm{OA}(N,k,s,2)$, we have
\(|E_{i,j}|=N/s\). Moreover, for any distinct
\(j_1,j_2\in[k]\),
$
|E_{i,j_1}\cap E_{i,j_2}|=\frac{N}{s^2},
$
since every ordered pair of levels occurs \(N/s^2\) times.

For a row \(\mathbf{y}\in A\), let \(d_i(\mathbf{y})\) be the number
of columns in which \(\mathbf{y}\) agrees with \(\mathbf{x}_i\).
Then
\[
\sum_{\mathbf{y}\in A}d_i(\mathbf{y})=\frac{kN}{s},
\qquad
\sum_{\mathbf{y}\in A}\binom{d_i(\mathbf{y})}{2}
=
\binom{k}{2}\frac{N}{s^2}.
\]
For \(1\leq d\leq k\),
$
d-\frac{2}{k}\binom{d}{2}
=
\frac{d(k-d+1)}{k}\geq1.
$
We have
\[
\begin{aligned}
\left|\bigcup_{j=1}^{k}E_{i,j}\right|
&\leq
\sum_{\mathbf{y}\in A}
\left(
d_i(\mathbf{y})
-\frac{2}{k}\binom{d_i(\mathbf{y})}{2}
\right)
=
\frac{kN}{s}
-\frac{2}{k}\binom{k}{2}\frac{N}{s^2}
=
\frac{N}{s^2}(ks-k+1).
\end{aligned}
\]
Therefore, the number of rows that agree with at least one of $\mathbf{x}_1,\mathbf{x}_2,\ldots,\mathbf{x}_m$ in at least one column is at most $mN(ks-k+1)/s^2$. For the existence of a row disjoint from all previously selected rows, it suffices that
$N> m\frac{N}{s^2}(ks-k+1),$ or equivalently,
\(s^2>m(ks-k+1)\).
Since \(m\leq r-1\), the condition
$
s^2>(r-1)(ks-k+1)
$
is sufficient.  Hence \(r\) pairwise disjoint rows can be selected
inductively.
\end{proof}

Let $A=(a_{ij})$ and $B=(b_{ij})$ be respectively $m\times n$ and
$u\times v$ matrices with entries from an abelian group $G$ with
binary operation $\ast$. Their \emph{tensor} or \emph{Kronecker product},
denoted by $A\otimes B$, is the $mu\times nv$ matrix
\small$$A\otimes B={\left(
        \begin{matrix}
a_{11}\ast B&a_{12}\ast B&\cdots&a_{1n}\ast B\\
a_{21}\ast B&a_{22}\ast B&\cdots&a_{2n}\ast B\\
\vdots&\vdots&&\vdots\\
a_{m1}\ast B&a_{m2}\ast B&\cdots&a_{mn}\ast B\\
 \end{matrix}
        \right)}, $$
where $a_{ij}\ast B$ stands for the $u\times v$ matrix with entries
$a_{ij}\ast b_{ws}$, $1\leq w\leq u$, $1\leq s\leq v$.

\begin{lem}\label{resolvable}
If there exists a completely resolvable $\mathrm{OA}(N_1, k, r, 2)$, an $\mathrm{OA}(N_2, k, s, 2)$ with $s > r$ containing $r$  pairwise disjoint rows $\mathbf{x}_1, \mathbf{x}_2, \dots, \mathbf{x}_r$, and an $\mathrm{OA}(\frac{N_1}{r}, l, r, 2)$, then there exists an NOA$((\frac{N_1N_2}{r},N_1),(s^kr^{l},r^{k+l}),2)$.
\end{lem}

\begin{proof}
Let  $A, B, C $ be an $\mathrm{OA}(N_1,k,r,2),$ an $\mathrm{OA}(N_2,k,s,2),$ an $\mathrm{OA}(u,l,r,2),$ respectively, where $u=\frac{N_1}{r}.$
Let
$
P=\{0,1,\ldots,r-1\},
\
Q=\{0,1,\ldots,s-1\}
$
be the level sets of \(A\) and \(B\), respectively. Since \(s>r\),
we identify $P$ with a subset of $Q$.

Since \(A\) is completely resolvable, its rows can be partitioned
into \(u=N_1/r\) resolution classes:
\[
A=
\begin{pmatrix}
R_1\\
R_2\\
\vdots\\
R_u
\end{pmatrix},
\]
where each \(R_h\) ,\(1\leq h\leq u\), is an \(r\times k\) array in which every level of
\( P \) occurs exactly once in each column.

Let
$
B'=\{\mathbf{x}_1,\mathbf{x}_2,\ldots,\mathbf{x}_r\}
$
be \(r\) pairwise disjoint rows of \(B\), and let \(B^*\) consist of
the remaining \(N_2-r\) rows. Write
$
\mathbf{x}_i=(x_{i,1},x_{i,2},\ldots,x_{i,k}), i\in [r].
$
Since the rows in \(B'\) are pairwise disjoint, for every
\(j\in[k]\), the elements
$
x_{1,j},x_{2,j},\ldots,x_{r,j}
$
are distinct.
For \(h\in [u]\), write the rows of \(R_h\) as
$
 p _{h,1}, p _{h,2},\ldots, p _{h,r},
$
where
$
 p _{h,i}
=
(p_{h,i,1},p_{h,i,2},\ldots,p_{h,i,k}).
$
Since \(R_h\) is a resolution class, for each \(j\),
$
\{p_{h,1,j},p_{h,2,j},\ldots,p_{h,r,j}\}
=
 P .$ Hence, for every \(h\in[u]\) and
\(j\in [k]\), the correspondence
\[
x_{i,j}\longmapsto p_{h,i,j},
\qquad 1\leq i\leq r,
\]
is a bijection between two \(r\)-subsets of \(Q\).
It can therefore be extended to a permutation
\[
\pi_{h,j}:Q\longrightarrow Q.
\]
Apply \(\pi_{h,j}\) to the \(j\)-th column of \(B\), for
\(j\in [k]\), and denote the resulting array by \(B_h\).
Since column-wise level permutations preserve the orthogonal array property,
$B_h$ is  an $\mathrm{OA}(N_2,k,s,2).$
Moreover, the selected \(r\) rows are transformed precisely into
\(R_h\). After arranging these rows at the bottom, we may write
\[
B_h
=
\begin{pmatrix}
B^*_{h}\\
R_h
\end{pmatrix},
\]
where \(B^*_{h}\) consists of the remaining \(N_2-r\) rows.

Let the rows of \(C\) be
$
\mathbf{c}_1,\mathbf{c}_2,\ldots,\mathbf{c}_u.$
For each \(h\in [u]\), define
\[
M_h=
\begin{pmatrix}
B^*_{h}
&
\mathbf{1}_{N_2-r}\otimes\mathbf{c}_h\\
R_h
&
\mathbf{1}_{r}\otimes\mathbf{c}_h
\end{pmatrix},
\]
where \(\mathbf{1}_a\) denotes the \(a\times1\) all-one vector. Now define
\[
A_1=
\begin{pmatrix}
M_1\\
M_2\\
\vdots\\
M_u
\end{pmatrix}.
\]
Then,  $A_1$ is an $\mathrm{OA}\left(\frac{N_1N_2}{r},s^kr^l,2\right).$

For two columns among the first \(k\) columns, each block
\(B_h\) is an \(\mathrm{OA}(N_2,k,s,2)\). Hence every ordered pair
of \(s\)-levels occurs
$
u\frac{N_2}{s^2}
$
times in \(A_1\).
For two columns among the last \(l\) columns, each row
\(\mathbf{c}_h\) of \(C\) is repeated \(N_2\) times. Since
$C$ is an  $\mathrm{OA}(u,l,r,2)$, every ordered pair of \(r\)-levels occurs
$
N_2\frac{u}{r^2}
$
times in \(A_1\).
Finally, we consider one column among the first \(k\) columns and one
among the last \(l\) columns. Fix \(a\in Q\) and
\(b\in P \). In any column of \(C\), the level \(b\) occurs
\(u/r\) times. For each corresponding block \(B_h\), the level
\(a\) occurs \(N_2/s\) times in any fixed column. Thus the ordered
pair \((a,b)\) occurs
$\frac{u N_2}{rs}$ times.
Therefore, $A_1$ is an $\mathrm{OA}\left(\frac{N_1N_2}{r},s^kr^l,2\right).$

Next, we retain only the last \(r\) rows of each block \(M_h\), and define
\[
A_2=
\begin{pmatrix}
R_1 & \mathbf{1}_r\otimes\mathbf{c}_1\\
R_2 & \mathbf{1}_r\otimes\mathbf{c}_2\\
\vdots & \vdots\\
R_u & \mathbf{1}_r\otimes\mathbf{c}_u
\end{pmatrix}.
\]
Then $A_2$ is an $\mathrm{OA}(N_1,k+l,r,2).$

Indeed, the first \(k\) columns of \(A_2\) are precisely $A$
 and hence have strength \(2\).
For two columns from the last \(l\) columns, every row of \(C\) is
repeated \(r\) times. Thus every ordered pair of \(r\)-levels occurs
$
r\frac{u}{r^2}
=
\frac{u}{r}
=
\frac{N_1}{r^2}
$
times. For one column from the first $k$ columns and one from the last $l$ columns, we take  $a,b\in P $. In every resolution class $R_h$, the level $a$ occurs exactly once in each of the first columns, while the corresponding entry in the last column is constant and equal to the relevant entry of $\mathbf{c}_h$. Since each level $b$ occurs $u/r$ times in every column of $C$, the ordered pair $(a,b)$ occurs
$
\frac{u}{r}
=
\frac{N_1}{r^2}
$
times. Hence,
$A_2$ is an $\mathrm{OA}(N_1,k+l,r,2).$

Further,  \(A_2\) is a subarray of \(A_1\), so  \((A_1,A_2)\) forms an
$\mathrm{NOA}\left(
\left(\frac{N_1N_2}{r},N_1\right),
\left(s^kr^l,r^{k+l}\right),
2\right).$
\end{proof}

\begin{thm}\label{4s^2}
	For any integer $s \ge 4$ with $s \neq 6$, there exists an $
	\mathrm{NOA}\left((4s^2, 8), (s^4 2^3, 2^7), 2\right).
	$
\end{thm}
\begin{proof}
Consider the array
\[
A=
\begin{pmatrix}
0&1&0&1&0&1&0&1\\
0&1&0&1&1&0&1&0\\
0&1&1&0&0&1&1&0\\
0&1&1&0&1&0&0&1
\end{pmatrix}^{T},
\]
it is an \(\mathrm{OA}(8,4,2,2)\). Moreover, \(A\) is completely
resolvable, since its rows can be partitioned into the four resolution
classes
\[
\{(0000),(1111)\},\quad
\{(0011),(1100)\},\quad
\{(0101),(1010)\},\quad
\{(0110),(1001)\}.
\]
Each resolution class is an \(\mathrm{OA}(2,4,2,1)\).

For every integer \(s\geq4\) with \(s\neq6\), there exists an
\(\mathrm{OA}(s^2,4,s,2)\) \cite{C.J}. Let
$B$ is an $\mathrm{OA}(s^2,4,s,2). $
For \(k=4\) and \(r=2\), the condition in Lemma~\ref{lem:disjoint-rows} becomes
$
s^2-4s+3=(s-1)(s-3)>0  $   for all \(s\geq4\), so \(B\) contains two pairwise disjoint
rows. In addition,  the array
\[
C=
\begin{pmatrix}
0&0&0\\
0&1&1\\
1&0&1\\
1&1&0
\end{pmatrix}
\]
is an \(\mathrm{OA}(4,3,2,2)\).
Therefore, there exists an
$
\mathrm{NOA}\left(
(4s^2,8), (s^4 2^3,2^7),2\right)$ by Lemma~\ref{resolvable}.
\end{proof}

 \begin{rmk}
The case $s=3$ is not covered by Theorem~\ref{4s^2}. Nevertheless, an $\mathrm{NOA}\big((36,8),(3^4 2^3,$ $2^7),2\big)$ is known to exist \cite{Lin1}. Combining this construction with Theorem~\ref{4s^2}, the corresponding existence statement holds for all integers \(s\geq3\) except \(s=6\).
\end{rmk}

\begin{lem}[\!\cite{A.S}]\label{lem:DS-resolvable}
An \(\mathrm{OA}(N,k,s,2)\) obtained by developing a
difference scheme is completely resolvable.
\end{lem}

\begin{lem}[\!\cite{A.S}]\label{lem:DS-pmn}
Let \(p\) be a prime and let \(m\geq n\geq1\). Then there exists a
$
D(p^m,p^m,p^n).
$
\end{lem}

\begin{lem}[\!\cite{A.S}]\label{lem:DS-2sn}
Let \(p\) be a prime power and let \(n\geq1\). Then there exists a
$D(2p^n,2p^n,p)$
based on the additive group of the finite field \(\mathbb{F}_p\).
\end{lem}

\begin{thm}\label{lem:NOA-pq}
Let \(p\) be a prime and \(q\) be a prime power, \(q>p\), and let
$
k=\min\{p^2,q+1\}.
$
If
$
q^2-k(p-1)q+(k-1)(p-1)>0,
$
then there exists an
$
\mathrm{NOA}\left(
(p^2q^2,p^3),
\left(
q^k p^{p+1},
p^{k+p+1}
\right),
2
\right).
$
\end{thm}

\begin{proof}
By Lemma~\ref{lem:DS-pmn}, taking \(m=2\) and \(n=1\), there exists a
$
D(p^2,p^2,p).
$
Developing this difference scheme yields an
$
\mathrm{OA}(p^3,p^2,p,2),
$
which is completely resolvable by Lemma~\ref{lem:DS-resolvable}.
Since deleting columns preserves both the orthogonal array property
and complete resolvability, there exists a completely resolvable
$
A=\mathrm{OA}(p^3,k,p,2),
$
where
$
k=\min\{p^2,q+1\}.
$

On the other hand, since \(q\) is a prime power, there exists an
$\mathrm{OA}(q^2,q+1,q,2)$ \cite{C.J}.
As \(k\leq q+1\), deleting \(q+1-k\) columns gives an
$\mathrm{OA}(q^2,k,q,2)=B.$
By the assumption
$
q^2-k(p-1)q+(k-1)(p-1)>0,
$
with \(s=q\) and \(r=p\), \(B\) contains at least \(p\) pairwise disjoint rows by Lemma~\ref{lem:disjoint-rows}.

Since \(p\) is a prime, the standard finite field construction \cite{C.J} gives an
$\mathrm{OA}(p^2,p+1,p,2)=C.$
Moreover, $N_1=p^3, N_2=q^2, r=p, l=p+1, $
$\frac{N_1}{p}=\frac{p^3}{p}=p^2.$
  Therefore, there exists an
$\mathrm{NOA}\left(
\left(p^2q^2,p^3\right),
\left(q^k p^{p+1},p^{k+p+1}\right),2\right)$
by Lemma~\ref{resolvable}.
\end{proof}

\begin{thm}\label{thm:large-NOA-family-2}
Let \(s\) be an odd prime power, \(q\) a prime power with \(q>s\), and let
\(n,m\geq2\). Set $k=\min\left\{2s^n,\,\frac{q^m-1}{q-1}\right\}.$
If $q^2-k(s-1)q+(k-1)(s-1)>0,$
then  for every integer $l$ satisfying
$2\leq l\leq 2\frac{s^n-1}{s-1}-1,$
there exists an
$\mathrm{NOA}\left(
(2s^nq^m,2s^{n+1}),
\left(q^ks^l,s^{k+l}\right),
2
\right).
$
\end{thm}
\begin{proof}
By Lemma~\ref{lem:DS-2sn}, there exists a
$
D(2s^n,2s^n,s).
$
Developing this difference scheme yields an
$\mathrm{OA}(2s^{n+1},2s^n,s,2),$ which is completely resolvable by Lemma~\ref{lem:DS-resolvable}.

Set
$
k=
\min\left\{
2s^n,\,
\frac{q^m-1}{q-1}
\right\}.
$
Since \(k\leq2s^n\) and $s$ is an odd prime power, deleting \(2s^n-k\) columns from the above array
gives a completely resolvable  $\mathrm{OA}(2s^{n+1},k,s,2)=A.$
  In the notation of Lemma~\ref{resolvable}, $N_1=2s^{n+1},\ r=s,$
and hence
$\frac{N_1}{r}=2s^n.$

On the other hand, since \(q\) is a prime power and \(m\geq2\), there
exists an
$
\mathrm{OA}\left(
q^m,\,
\frac{q^m-1}{q-1},\,
q,\,
2
\right)$ \cite{C.J}.
Since
$
k\leq\frac{q^m-1}{q-1},
$
deleting some columns gives an
$\mathrm{OA}(q^m,k,q,2)=B.$ Furthermore, $q^2-k(s-1)q+(k-1)(s-1)>0 $ by assumption,
  \(B\) contains at least \(s\) pairwise disjoint rows by Lemma~\ref{lem:disjoint-rows}.

For \(n\geq2\), there exists an
$
\mathrm{OA}\left(
2s^n,\,
2\frac{s^n-1}{s-1}-1,\,
s,\,
2
\right)$ from \cite{A.S}.
Therefore, there exists an
$\mathrm{OA}(2s^n,l,s,2)=\mathrm{OA}\left(\frac{N_1}{r},l,s,2\right)=C $ by deleting some columns  for  $2\leq l\leq 2\frac{s^n-1}{s-1}-1.$

To sum up, there exists an
$
\mathrm{NOA}\left(
(2s^nq^m,2s^{n+1}),
\left(q^ks^l,s^{k+l}\right),
2 \right) $ by  Lemma~\ref{resolvable}  with
$
N_1=2s^{n+1},
\
N_2=q^m,
\
r=s.
$
\end{proof}	

\begin{rmk}
By combining Lemmas~\ref{lem:disjoint-rows}, \ref{lem:DS-resolvable} and \ref{lem:DS-2sn},
we can obtain many infinite families of NOAs by
Lemma~\ref{resolvable}. For brevity, we only present several representative families here.
\end{rmk}	
	
\subsection{Constructions of NOA via product construction}

In  \cite{Pang2026}, Pang et al. established some results on NOAs  from the product construction of OAs. In fact, some optimal NOAs can be obtained from the product construction of tight OAs.

\begin{lem}[\!\cite{Pang2026}]\label{A,B}
	If there is an $\mathrm{OA}(N_1, r_1r_2 \cdots r_m, t)$ and an $\mathrm{OA}(N_2, s_1 s_2\cdots s_k, t)$,  $m \leq k$. Then there exists an
	$	\mathrm{NOA}\bigl((N_1 N_2,\ N_2),\ ((r_1 s_1) (r_2 s_2)\cdots (r_m s_m) s_{m+1} \cdots s_k,\ s_1 s_2\cdots s_k),\ t\bigr). 	$
\end{lem}

\begin{thm}\label{N1+N2}
	If there is a tight $\mathrm{OA}(N_1, r_1 r_2\cdots r_m, t)$ and an $\mathrm{OA}(N_2,  s_1 s_2 \cdots s_k, t)$,   $m \leq k$. Then there exists an optimal
$\mathrm{NOA}\bigl((N_1 N_2,\ N_2),\ ((r_1 s_1)  \cdots (r_m s_m) s_{m+1} \cdots s_k,\ s_1 s_2 \cdots s_k),\ t\bigr).$
\end{thm}

\begin{proof}
Apply Lemma~\ref{A,B} to the tight $\OA(N_1,r_1r_2\cdots r_m,t)$ and the $\OA(N_2,s_1s_2\cdots s_k,t)$. The resulting nested array has ratios $(r_1,r_2,\ldots,r_m,1,1,\ldots,1)$.

Let $R_t(r_1,\ldots,r_m)$ denote the Rao expression from Lemma~\ref{Rao bound}, where a maximum level coordinate is distinguished when $t$ is odd. The terms in Lemma~\ref{lem:eigenvalues} involving any of the last $k-m$ coordinates vanish, because the corresponding ratio minus one equals zero. Consequently,
\[
N\ge N_2 R_t(r_1,\ldots,r_m)=N_1 N_2,
\]
and equality holds by tightness. Thus, The resulting NOA is optimal.
\end{proof}

\begin{thm}\label{3-19}
Let $p,q$ be prime powers, $m,n\ge2$, and $r=(p^m-1)/(p-1)$.
Suppose   $U_1,U_2,\ldots,U_r$ are subspaces of $\FF_q^n$,  satisfying
$ \dim U_i=a_i\ge1,\ U_i\cap U_j=\{0\}\ (i\ne j).$
Let $l=\frac{q^n-1}{q-1}-\sum_{i=1}^r\frac{q^{a_i}-1}{q-1}.$
Then there exists an optimal
$ \NOA\left((p^m q^n,q^n),
 \bigl((pq^{a_1})(pq^{a_2})\cdots(pq^{a_r})q^l,\right.$ $\left.(q^{a_1})^1(q^{a_2})^1\cdots (q^{a_r})^1q^l\bigr),2\right).$
\end{thm}
\begin{proof}
For each $1\le i\le r$, choose a basis
$\{u_{i1},u_{i2},\ldots,u_{ia_i}\}$ of $U_i$.
Since $U_i\cap U_j=\{0\}$ for all distinct $i,j$,
we have $l\ge 0$.
Let $w_1,w_2,\ldots,w_l$ be representatives
of the one-dimensional subspaces of $\FF_q^n$
not contained in any $U_i$.

For each $1\le i\le r$, let $S_i$ be a set of
$q^{a_i}$ symbols and fix a bijection
$\varphi_i:\FF_q^{a_i}\to S_i$.
For $x\in\FF_q^n$, define
\[
f_i(x)=\varphi_i(x\cdot u_{i1},
x\cdot u_{i2},\ldots,x\cdot u_{ia_i}),
\quad 1\le i\le r,
\]
and
\[
g_j(x)=x\cdot w_j,\quad 1\le j\le l.
\]
Furthermore, define  the array
\[
B=\big(f_1(x),f_2(x),\ldots,f_r(x),
g_1(x),g_2(x),\ldots,g_l(x)\big)_{x\in\FF_q^n}.
\]
Then $B$ is an $\OA(q^n,(q^{a_1})^1(q^{a_2})^1\cdots (q^{a_r})^1q^l,2).$

Since $U_i\cap U_j=\{0\}$ for $i\ne j$,
the vectors $u_{i1},\ldots,u_{ia_i},
u_{j1},\ldots,u_{ja_j}$
are linearly independent. Together with the
bijectivity of $\varphi_i$ and $\varphi_j$,
this implies that every ordered pair in
$S_i\times S_j$ occurs exactly
$q^{n-a_i-a_j}$ times in columns $f_i$ and $f_j$.
Similarly, since $w_j\notin U_i$, the vectors
$u_{i1},\ldots,u_{ia_i},w_j$ are linearly
independent. Hence every ordered pair in
$S_i\times\FF_q$ occurs exactly
$q^{n-a_i-1}$ times in columns $f_i$ and $g_j$.
For distinct $j,h$, the vectors $w_j$ and $w_h$
are linearly independent. Thus every ordered
pair in $\FF_q\times\FF_q$ occurs exactly
$q^{n-2}$ times in columns $g_j$ and $g_h$.
Therefore,   $B$ is an $\OA(q^n,(q^{a_1})^1(q^{a_2})^1\cdots (q^{a_r})^1q^l,2).$

Let $v_1,v_2,\ldots,v_r$ be representatives
of the one-dimensional subspaces of $\FF_p^m$,
and define $h_i(y)=y\cdot v_i$ for
$y\in\FF_p^m$ and $1\le i\le r$.
Since any two distinct representatives are linearly
independent, the array
$H=(h_1(y),h_2(y),\ldots,h_r(y))_{y\in\FF_p^m}$
is an $\OA(p^m,r,p,2)$.

For each $1\le i\le r$, let $T_i$ be a set of
$pq^{a_i}$ symbols containing $S_i$, and choose
a bijection
\[
\psi_i:\FF_p\times S_i\to T_i
\]
such that $\psi_i(0,s)=s$ for all $s\in S_i$.

For $(y,x)\in\FF_p^m\times\FF_q^n$, define
\[
A=\big(
\psi_1(h_1(y),f_1(x)),\psi_2(h_2(y),f_2(x)),\ldots,
\psi_r(h_r(y),f_r(x)),
g_1(x),g_2(x),\ldots,g_l(x)
\big)_{(y,x)\in\FF_p^m\times\FF_q^n}.
\]
It is straightforward  to check that
$A$ is an  $\OA(p^mq^n,(pq^{a_1})\cdots(pq^{a_r})q^l,2).$

Moreover, since $h_i(0)=0$ and $\psi_i(0,s)=s$, $1\le i\le r$,
the rows of $A$ corresponding to $y=0$ form
precisely the array $B$. This gives the asserted
nested orthogonal array.

The level ratios are $p$ for the first $r$
columns and $1$ for the remaining $l$ columns.
By Lemma~\ref{lem:eigenvalues},
\[
N\ge q^n\{1+r(p-1)\}=p^mq^n.
\]
Since the constructed outer array has exactly
$p^mq^n$ rows, the bound is attained.
Thus the construction is optimal.
\end{proof}

\begin{cor} \label{Cor4.29}
Let $p,q$ be prime powers, $m,n\ge2$, and let $a\mid n$, $a\ge1$.
If
$
 r=\frac{p^m-1}{p-1}\le\frac{q^n-1}{q^a-1},\
 l=\frac{q^n-1-r(q^a-1)}{q-1},
$
then there exists an optimal
$ \NOA((p^m q^n,q^n),((pq^a)^r q^l,(q^a)^r q^l),2).$
\end{cor}
\begin{proof}
 View $\mathbb{F}_{q^n}$ as an $n$-dimensional vector space over $\mathbb{F}_q$.
The one-dimensional $\mathbb{F}_{q^a}$-subspaces of $\mathbb{F}_{q^n}$ take the form $\alpha\mathbb{F}_{q^a}$ for nonzero $\alpha\in\mathbb{F}_{q^n}$.
Each such subspace has dimension $a$ over $\mathbb{F}_q$, distinct subspaces intersect only at $\{0\}$, and the total number of them is $(q^n-1)/(q^a-1)$.
Select any $r$ of these subspaces and apply Theorem~\ref{3-19}, an optimal
$ \NOA((p^m q^n,q^n),((pq^a)^r q^l,(q^a)^r q^l),2) $ exists.
\end{proof}

\begin{rmk}
Theorem~\ref{3-19} allows the case $a_i=1$. Let
$ r=(p^m-1)/(p-1),\ b=(q^n-1)/(q-1).$
For $r\le b$, choose $r$ distinct one-dimensional subspaces to obtain
the optimal $ \NOA((p^m q^n,q^n),((pq)^r q^{b-r},  q^b),2).$
Interchanging $(p,m)$ and $(q,n)$ when $b\le r$ gives the optimal
$ \NOA((p^m q^n,p^m),((pq)^b p^{r-b},p^r),2).$
The family cited in [15], for which $k=\min\{r,b\}$, yields an existence result via the product construction combined with column deletion.
For its orientation with inner size $p^m$, the tight-constituent
argument proves optimality automatically when $b\le r$.
When $r<b$,   this argument does not suffice to prove optimality.
\end{rmk}

The known OAs listed in the following table are from the monograph \cite{A.S} or the website:
\begin{center}
	http://neilsloane.com/oadir/index.html.
\end{center}
By applying Theorem~\ref{N1+N2}, new NOAs can be obtained, as listed in
Table~1. Here we list only some of the resulting NOAs with relatively small run sizes.
\begin{table}[htbp]
	\centering
	\caption{Optimal NOAs}
	\label{tab:optimal_noas}
	\begin{tabular}{ll}
		\hline
		 \textbf{Known OAs}& \textbf{Optimal NOAs} \\
		\hline

$\mathrm{OA}(8,4,2,3)$ and $\mathrm{OA}(24,3^1 2^4,3)$ &		$\mathrm{NOA}((192,24),(6^1 4^3 2^1,3^1 2^4),3)$  \\
$\mathrm{OA}(8,4,2,3)$ and $\mathrm{OA}(32,4^2 2^4,3)$ 	&	$\mathrm{NOA}((256,32),(8^2 4^2 2^2,4^2 2^4),3)$  \\
$\mathrm{OA}(8,4,2,3)$ and $\mathrm{OA}(48,6^1 2^7,3)$ 	&	$\mathrm{NOA}((384,48),(12^1 4^3 2^4,6^1 2^7),3)$ \\
$\mathrm{OA}(8,4,2,3)$ and $\mathrm{OA}(40,5^1 2^6,3)$ &	$\mathrm{NOA}((320,40),(10^1 4^3 2^3,5^1 2^6),3)$ \\
$\mathrm{OA}(8,4,2,3)$ and $\mathrm{OA}(48,3^1 2^9,3)$	& 	$\mathrm{NOA}((384,48),(6^1 4^3 2^6,3^1 2^9),3)$  \\
$\mathrm{OA}(8,4,2,3)$ and $\mathrm{OA}(54,3^5 2^1,3)$	& 	$\mathrm{NOA}((432,54),(6^4 3^1 2^1,3^5 2^1),3)$  \\
$\mathrm{OA}(8,4,2,3)$ and $\mathrm{OA}(72,3^2 2^{12},3)$ &		$\mathrm{NOA}((576,72),(6^2 4^2 2^{10},3^2 2^{12}),3)$  \\
$\mathrm{OA}(8,4,2,3)$ and $\mathrm{OA}(48,4^1 3^1 2^4,3)$	 & 	$\mathrm{NOA}((384,48),(8^1 6^1 4^2 2^2,4^1 3^1 2^4),3)$ \\
		\hline
	\end{tabular}
\end{table}

In each row of Table~1, the binary tight constituent multiplies
the first four factor levels of the second constituent.
All remaining factors retain their levels.
The modified ratios consist of four copies of $2$, while the remaining ratios equal $1$.
Thus Lemma~\ref{lem:eigenvalues} gives
$N\ge N_2(1+4+3)=8N_2$, which matches the listed run size of the outer array.

\section{Conclusion}

In this paper, we have developed several construction methods
for nested orthogonal arrays by employing difference schemes,
resolvable orthogonal arrays, and direct products.
These methods yield several new infinite families of NOAs
with various strengths and level structures, thereby enriching
the existing construction theory of NOAs.

Several problems remain open.
It would be of interest to develop more general construction
methods for NOAs with diverse level structures, particularly
for those of higher strength.
The two conjectures proposed in this paper also remain open.
We hope that further investigations of these problems will
lead to new constructions and a better understanding of
the existence of NOAs.

\vskip 12pt
\noindent
\textbf{Declaration of competing interest}

The authors declare that they have no known competing financial interests or personal relationships that could have appeared to influence the work reported in this paper.

\vskip 12pt
\noindent
\textbf{ Data availability}

No data was used for the research described in the article.

\vskip 12pt

\noindent
\textbf{Acknowledgments}

The work  was funded by Science Research Project of Hebei Education Department under Grant JCZX2026032, the Natural Science Foundation of Hebei Province under Grant A2025205023, the Project Supported by Science Foundation of Hebei Normal University under Grant  L2026J01.

\end{document}